\documentclass[a4paper]{amsproc}

\usepackage[T1]{fontenc}
\usepackage{lmodern}
\usepackage{amssymb,mathtools}
\usepackage{microtype}
\usepackage[hidelinks]{hyperref}
\hypersetup{
  pdftitle={Halmos positive definiteness without commutativity},
  pdfauthor={Jan Stochel and Jerzy Bartlomiej Stochel},
  pdfsubject={Counterexamples for unbounded operators and for pairs with one bounded component},
  pdfkeywords={Halmos positive definiteness, subnormality, normal extension, unbounded operators}
}

\newtheorem{theorem}{Theorem}[section]
\newtheorem{proposition}[theorem]{Proposition}
\newtheorem{lemma}[theorem]{Lemma}
\newtheorem{corollary}[theorem]{Corollary}
\theoremstyle{remark}
\newtheorem{remark}[theorem]{Remark}

\numberwithin{equation}{section}
\newcommand{\C}{\mathbb C}
\newcommand{\R}{\mathbb R}
\newcommand{\Nzero}{\mathbb Z_+}
\newcommand{\Disk}{\mathbb D}
\newcommand{\HH}{\mathcal H}
\newcommand{\DD}{\mathcal D}
\newcommand{\LL}{\mathcal L}
\newcommand{\FF}{\mathcal F}
\newcommand{\Qcal}{\mathcal Q}
\newcommand{\dz}{\partial_z}
\newcommand{\dzb}{\partial_{\bar z}}
\newcommand{\ip}[2]{\langle #1,#2\rangle}
\newcommand{\norm}[1]{\lVert #1\rVert}
\newcommand{\abs}[1]{\lvert #1\rvert}
\DeclareMathOperator{\Dom}{Dom}
\DeclareMathOperator{\supp}{supp}
\DeclareMathOperator{\spanop}{span}
\DeclareMathOperator{\esssup}{ess\,sup}

\title[Positive definiteness without commutativity]
{Halmos positive definiteness without commutativity}
\author[Jan Stochel]{Jan Stochel}
\thanks{The research of the first author was supported by the National
Science Centre, Poland, under OPUS grant no.~DEC-2024/55/B/ST1/00280.}
\address{Institute of Mathematics, Jagiellonian University,
\L{}ojasiewicza 6, 30-348 Krak\'ow, Poland}
\email{jan.stochel@uj.edu.pl}
\author[Jerzy B. Stochel]{Jerzy Bart\l{}omiej Stochel}
\address{Faculty of Applied Mathematics, AGH University of Krakow,
al. Mickiewicza 30, 30-059 Krak\'ow, Poland}
\email{stochel@agh.edu.pl}
\date{}

\begin{document}

\begin{abstract}
We give explicit counterexamples to the implication from Halmos positive
definiteness to commutativity for unbounded operators on a common dense
invariant domain.
Both orders of the pair are positive definite, the commutator is the
identity, and every complex linear combination is subnormal. One
component can be chosen to extend to a boundedly invertible normal
contraction. On the plane, every linear combination has a normal closure
with the same invariant core. The construction combines classical
canonical operators with Stochel's positivity criterion. We describe
the required domains and compare the example with known sufficient
conditions for joint subnormality.
\end{abstract}

\maketitle

\section{Introduction and the main result}

The Halmos--Bram criterion characterizes bounded subnormal operators by
positive definiteness \cite{Hal50,Bram55}. Ito extended it to commuting
bounded families \cite{Ito58}. Stochel proved that, for bounded
operators, Halmos positivity itself forces commutativity
\cite[Theorem~3.2]{Sto98}. For unbounded operators on a common invariant
domain, this implication fails. We give an explicit counterexample in
which every complex linear combination is subnormal and one component
can be chosen to extend to a boundedly invertible normal operator.

Let $\DD$ be a dense linear subspace of a complex Hilbert space $\HH$,
and let $A_1,A_2\colon\DD\to\DD$ be linear operators. Inner products are linear in the
first variable. Put $\Nzero=\{0,1,2,\ldots\}$ and
$A^\alpha=A_1^mA_2^n$ for $\alpha=(m,n)\in\Nzero^2$.
The ordered pair $A=(A_1,A_2)$ is \emph{$H$-positive definite} if
\begin{equation}\label{eq:Hpositive}
 \mathcal P_A(f):=
 \sum_{\alpha,\beta\in\Nzero^2}
 \ip{A^\alpha f_\beta}{A^\beta f_\alpha}\geq0
\end{equation}
for every finitely supported family $(f_\alpha)$ in $\DD$.
All sums indexed by vector families below are finite. The pair is
\emph{jointly subnormal} if there exist normal extensions $N_1,N_2$
on a Hilbert space containing $\HH$ as a closed subspace, with
commuting spectral measures and $N_j|_\DD=A_j$ for $j=1,2$. We call such normal operators
\emph{strongly commuting}.
A single operator is \emph{subnormal} if it has a normal extension on
a possibly larger Hilbert space.

The implication from \eqref{eq:Hpositive} to commutativity is
assertion~(J) in \cite[p.~431]{Sto98}. That paper records a gap,
noticed by J.~Niechwiej, in the proof of \cite[Theorem~4.2]{Jor87},
and proposes its algebraic characterization of $H$-positive pairs
as a route to a counterexample. We realize this strategy using
Wirtinger differentiation and coordinate multiplication. After one
formal adjoint and a scalar rescaling, the underlying canonical
relations are those of von Neumann \cite[p.~61, footnote~37]{vN42};
Section~\ref{subsec:von-neumann} explains the correspondence.

The main point is the explicit failure of assertion~(J), including
a realization in which one component extends to a boundedly invertible
normal operator on the ambient Hilbert space. We use
Stochel's criterion as an existing tool. The accompanying closure,
range, and spectral descriptions are applications of standard
Cauchy--Riemann theory, with the sources and domain identifications
specified below.

Write $dA=dx\,dy$, let $\Disk=\{z\in\C:\abs{z}<1\}$, and set
\[
 \dz=\frac12(\partial_x-i\partial_y),\qquad
 \dzb=\frac12(\partial_x+i\partial_y).
\]

\begin{theorem}\label{thm:main}
Let $\Omega\subseteq\C$ be nonempty and open, and put
\[
 \HH_\Omega=L^2(\Omega,dA),\qquad
 \DD_\Omega=C_c^\infty(\Omega),\qquad
 P_\Omega f=\dz f,\qquad Z_\Omega f=zf
 \quad(f\in\DD_\Omega).
\]
The operators $P_\Omega$ and $Z_\Omega$ are formally normal and
nonsymmetric on the common dense invariant domain $\DD_\Omega$;
$P_\Omega$ is unbounded.
Both ordered pairs are $H$-positive definite, and
\begin{equation}\label{eq:maincomm}
 P_\Omega Z_\Omega-Z_\Omega P_\Omega=I_{\DD_\Omega}.
\end{equation}
For $A_\Omega=(P_\Omega,Z_\Omega)$, the Halmos form in
\eqref{eq:Hpositive} has the following squared-norm representation
for all finitely supported families $(f_{m,n})_{m,n\geq0}$ in
$\DD_\Omega$:
\begin{equation}\label{eq:mainidentity}
 \mathcal P_{A_\Omega}(f)
 =\left\|\sum_{m,n\geq0}(-1)^m\bar z^{\,n}\dzb^{\,m}f_{m,n}
   \right\|_{L^2(\Omega)}^2.
\end{equation}
Every operator $aP_\Omega+bZ_\Omega$, $a,b\in\C$, with domain
$\DD_\Omega$ is subnormal, but neither ordering of the pair is jointly
subnormal. Moreover:
\begin{enumerate}
\item[\textup{(i)}]
On the plane, every $aP_\C+bZ_\C$ has a normal closure, and
$\DD_\C$ is a core for each of these closures. Both $P_\C$ and
$Z_\C$ are unbounded.
\item[\textup{(ii)}]
On the unit disk, $P_\Disk$ is unbounded, whereas $Z_\Disk$ extends
to a bounded normal operator of norm $1$. The closure of $P_\Disk$
has domain $H_0^1(\Disk)$ and is not normal.
\end{enumerate}
\end{theorem}

The general factorization \eqref{eq:factor} specializes to
\eqref{eq:mainidentity} for $(P_\Omega,Z_\Omega)$ and to
\eqref{eq:reverseidentity} for the reversed pair. These squared-norm
identities make positivity explicit; the substitutions and the order
of the factors are explained in the proof of Proposition~\ref{prop:basic}.

In \textup{(ii)}, the pair retains its common domain
$C_c^\infty(\Disk)$; boundedness refers to the ambient $L^2$ norm.
Corollary~\ref{cor:invertible} makes the bounded component invertible
by an affine change preserving the commutator. Proposition~\ref{prop:diskclosure}
gives $\sigma(\overline{P_\Disk})=\C$ and empty point spectrum.
Section~\ref{sec:construction} proves positivity and noncommutativity.
Section~\ref{sec:closures} constructs the normal extensions and the
boundedly invertible variant, and completes the proof of the theorem.

\section{A same-domain form of Stochel's criterion}\label{sec:algebra}

For a dense linear subspace $\DD\subseteq\HH$, let
$\LL^\#(\DD)$ consist of the operators $S\colon\DD\to\DD$ such that
$\DD\subseteq\Dom(S^*)$ and $S^*(\DD)\subseteq\DD$, and put
$S^\#=S^*|_\DD$. These operators are closable, and
$(ST)^\#=T^\#S^\#$ and $(S^\#)^\#=S$.
A densely defined operator is \emph{formally normal} if
$\Dom(S)\subseteq\Dom(S^*)$ and
$\norm{Su}=\norm{S^*u}$ on $\Dom(S)$.
For $S\in\LL^\#(\DD)$, polarization shows that this is equivalent to
$S^\#S=SS^\#$ on $\DD$.
A \emph{core} for a closed operator $T$ is a subspace of its domain
on which its restriction has closure $T$.

The equivalence of \textup{(i)} and \textup{(iii)} below is a
same-domain consequence of \cite[Theorem~2.1]{Sto98}; the squared-norm
identity comes from the calculation in \cite[(2.1)]{Sto98}.
We prove the three-index
test \textup{(ii)} directly and use the cited factorization for the
converse. The key step in the direct argument is a
common-domain version of the zero-diagonal block-matrix argument used
for bounded jointly hyponormal operators; compare
\cite[Lemma~2 and Remark~4, p.~418]{Ath88}.

\begin{lemma}\label{lem:factor}
Let $S,T\in\LL^\#(\DD)$ be formally normal. The following conditions are
equivalent:
\begin{enumerate}
\item[\textup{(i)}] $(S,T)$ is $H$-positive definite;
\item[\textup{(ii)}] \eqref{eq:Hpositive} holds for $A=(S,T)$ and all families supported in
$\{(0,0),(1,0),(0,1)\}$;
\item[\textup{(iii)}] $S^\#T=TS^\#$ on $\DD$.
\end{enumerate}
Under these conditions, $(T,S)$ is also $H$-positive definite, and
every finitely supported family $f$ in $\DD$ satisfies
\begin{equation}\label{eq:factor}
 \mathcal P_{(S,T)}(f)
 =\left\|\sum_{m,n\geq0}(T^\#)^n(S^\#)^m f_{m,n}\right\|^2.
\end{equation}
\end{lemma}

\begin{proof}
Clearly \textup{(i)} implies \textup{(ii)}. For a family supported at
the three stated indices, write $f_{0,0}=w$, $f_{1,0}=u$ and
$f_{0,1}=v$. Expanding the form and using formal normality gives
\begin{equation}\label{eq:threepoint}
 \mathcal P_{(S,T)}(f)
 =\norm{w+S^\#u+T^\#v}^2
   +2\operatorname{Re}\ip{Cv}{u},
 \qquad C=T^\#S-ST^\#.
\end{equation}
For $v\in\DD$, choose $u=-Cv$ and $w=-S^\#u-T^\#v$;
all these vectors lie in $\DD$. Condition~\textup{(ii)} yields
$-2\norm{Cv}^2\geq0$, so $C=0$. Taking formal adjoints proves
\textup{(iii)}.

Conversely, under \textup{(iii)}, take $A_1=N_1=S$, $A_2=N_2=T$,
and $\DD_1=\DD_2=\DD$ in \cite[Section~2]{Sto98}.
Conditions \textup{(F1)--(F4)} follow from the hypotheses;
invariance under the formal adjoints and the zeroth powers give
\textup{(F5)--(F6)}. The factorization calculation \cite[(2.1)]{Sto98} yields
\eqref{eq:factor}, so \textup{(i)} follows.
Taking formal adjoints in \textup{(iii)} gives $T^\#S=ST^\#$;
the same argument applies to $(T,S)$.
\end{proof}

The argument uses neither $ST=TS$ nor $S^\#T^\#=T^\#S^\#$.

The following elementary consequence relates positivity to subnormality
of linear combinations under formal normality.

\begin{corollary}\label{cor:pencil-positivity}
Let $S,T\in\LL^\#(\DD)$ be formally normal.
If $S+tT$, with domain $\DD$, is subnormal for every $t\in\C$,
then both $(S,T)$ and $(T,S)$ are $H$-positive definite.
\end{corollary}

\begin{proof}
Put $R=S^\#T-TS^\#$ and $Q_t=S+tT$.
Subnormality gives $\norm{Q_t^\#f}\leq\norm{Q_tf}$ for $f\in\DD$.
Since $Q_t^\#=S^\#+\bar tT^\#$, formal normality yields
\[
 0\leq\norm{Q_tf}^2-\norm{Q_t^\#f}^2
 =\ip{(tR+\bar tR^\#)f}{f}
 \qquad(t\in\C,\ f\in\DD).
\]
Taking $t=\pm1,\pm i$ gives $\ip{Rf}{f}=0$ for every $f\in\DD$.
Polarization gives $R=0$, and Lemma~\ref{lem:factor} proves the assertion.
\end{proof}

\section{Positivity and noncommutativity}
\label{sec:construction}\label{subsec:basic}

The next proposition establishes the counterexample on any nonempty
open set. Normal extensions and closures are treated separately in
Section~\ref{sec:closures}.

\begin{proposition}\label{prop:basic}
Let $\Omega\subseteq\C$ be nonempty and open. The operators
$P_\Omega$ and $Z_\Omega$ belong to $\LL^\#(\DD_\Omega)$, are
formally normal and nonsymmetric, and satisfy
$[P_\Omega,Z_\Omega]=I_{\DD_\Omega}$.
Both ordered pairs are $H$-positive definite, with the factorization
\eqref{eq:mainidentity} for $(P_\Omega,Z_\Omega)$.
Neither pair is jointly subnormal, and $P_\Omega$ is unbounded.
\end{proposition}

\begin{proof}
The dense test-function domain $\DD_\Omega$ is invariant under
$\dz$, $\dzb$, $M_z$ and $M_{\bar z}$. Integration by parts gives
\begin{equation}\label{eq:formal}
 P_\Omega^\#=-\dzb,\qquad Z_\Omega^\#=M_{\bar z}|_{\DD_\Omega},
 \qquad P_\Omega^\#Z_\Omega=Z_\Omega P_\Omega^\#.
\end{equation}
The last identity follows from $\dzb z=0$. Commutation of mixed
partial derivatives and of multipliers gives formal normality.
Neither operator is symmetric, since
\[
 P_\Omega-P_\Omega^\#=\partial_x,
 \qquad Z_\Omega-Z_\Omega^\#=2iM_y,
\]
and neither expression vanishes on every test function.
The product rule $\dz(zf)=f+z\dz f$ proves
\eqref{eq:maincomm}.

For positivity, apply Lemma~\ref{lem:factor}. With
$(S,T)=(P_\Omega,Z_\Omega)$, the summand
$(T^\#)^n(S^\#)^m f_{m,n}$ in \eqref{eq:factor} becomes
$(-1)^m\bar z^{\,n}\dzb^{\,m}f_{m,n}$ by \eqref{eq:formal}.
Thus \eqref{eq:factor} is exactly \eqref{eq:mainidentity} in this case.
For the reverse order, take $(S,T)=(Z_\Omega,P_\Omega)$ in the same
factorization. This gives
\begin{equation}\label{eq:reverseidentity}
 \mathcal P_{(Z_\Omega,P_\Omega)}(f)
 =\left\|\sum_{m,n\geq0}(-1)^n
       \dzb^{\,n}(\bar z^{\,m}f_{m,n})\right\|^2.
\end{equation}
Unlike in \eqref{eq:mainidentity}, the derivatives in
\eqref{eq:reverseidentity} act on the entire product
$\bar z^{\,m}f_{m,n}$. This order is prescribed by
$(T^\#)^n(S^\#)^m$ in \eqref{eq:factor}; the differentiation and
multiplication factors cannot be interchanged.

For nonzero $\varphi\in\DD_\Omega$, the functions
$\varphi_j=e^{ijx}\varphi$ have constant norm, whereas
\[
 \norm{P_\Omega\varphi_j}
 \geq\frac j2\norm\varphi-\norm{P_\Omega\varphi}
 \longrightarrow\infty.
\]
Thus $P_\Omega$ is unbounded for every nonempty open $\Omega$.

Joint subnormality on a common invariant domain implies commutativity
\cite[p.~432]{Sto98}: the domain lies in both product domains of the
strongly commuting normal extensions, where the joint spectral theorem
makes the products agree. Thus \eqref{eq:maincomm} excludes joint
subnormality in both orders.
\end{proof}

The factorization also identifies a specific obstruction to constructing
joint extensions by coordinate shifts on a quotient space.

\begin{remark}\label{rem:nullspace}
Let $\mathcal F_\Omega$ be the space of finitely supported
$\DD_\Omega$-valued families on $\Nzero^2$, and let
$\mathcal N_\Omega$ be the null space of the linear map inside the norm in
\eqref{eq:mainidentity}. The first coordinate shift
$(E_1f)_{0,n}=0$, $(E_1f)_{m,n}=f_{m-1,n}$ for $m\geq1$
does not preserve $\mathcal N_\Omega$.
Indeed, take $0\ne h\in\DD_\Omega$ and let the only nonzero entries
of $f$ be $f_{0,0}=\bar z h$, $f_{0,1}=-h$. Then
\[
 \mathcal P_{(P_\Omega,Z_\Omega)}(f)=0,\qquad
 \mathcal P_{(P_\Omega,Z_\Omega)}(E_1f)
 =\norm{-\dzb(\bar z h)+\bar z\dzb h}^2=\norm h^2>0.
\]
Thus $E_1$ does not descend to $\mathcal F_\Omega/\mathcal N_\Omega$.
This explains why the first-shift formula in
\cite[(2.9), pp.~434--435]{Sto98} is restricted to indices in
$\Nzero\times\{0\}$, rather than imposed on arbitrary two-index
representations. In this example the two generated spaces can both
equal $\DD_\Omega$; the restriction concerns the representations
on which the shift formula is valid.
\end{remark}

\section{Normal extensions, closures, and the bounded component}
\label{sec:closures}

\subsection{Normal models and restrictions}\label{subsec:models}

We recall the standard normal models and their cores in the form
needed for the construction.

\begin{lemma}\label{lem:normalmodels}
On $L^2(\C)$, define
\begin{equation}\label{eq:Ndomain}
 \Dom(N)=H^1(\R^2),\qquad Nf=\dz f,
\end{equation}
where the derivative is weak, and let $M_z$ be maximal multiplication
by $z$, with domain $\{f\in L^2(\C):zf\in L^2(\C)\}$.
Both operators are normal, $\DD_\C$ is an invariant core for each,
and
\begin{equation}\label{eq:planeclosure}
 \overline{P_\C}=N,\qquad \overline{Z_\C}=M_z.
\end{equation}
Moreover, $Z_\C$ is unbounded, and
\begin{equation}\label{eq:energy}
 \norm{\dz f}_{L^2(\C)}^2
 =\frac14\left(\norm{\partial_x f}_{L^2(\C)}^2
              +\norm{\partial_y f}_{L^2(\C)}^2\right)
 \quad(f\in H^1(\R^2)).
\end{equation}
For every nonempty open $\Omega\subseteq\C$, zero extension identifies
$N$ and $M_z$ as separate normal extensions of $P_\Omega$ and
$Z_\Omega$. The maximal multiplier by $z$ on $L^2(\Omega)$ is also
a normal extension of $Z_\Omega$.
\end{lemma}

\begin{proof}
Let $\FF$ be the unitary Fourier transform on $L^2(\R^2)$, with
$\FF(\partial_x f)=i\xi\FF f$ and
$\FF(\partial_y f)=i\eta\FF f$. The symbol
$p(\xi,\eta)=(i\xi+\eta)/2$ satisfies
$|p(\xi,\eta)|^2=(\xi^2+\eta^2)/4$.
Thus $N=\FF^{-1}M_p\FF$, where $M_p$ has its maximal multiplication
domain. This proves normality and \eqref{eq:energy}.
Maximal multiplication by $z$ is normal as well.

The graph norms of $N$ and $M_z$ are, respectively, equivalent to the
$H^1$ norm and equal to the norm of $L^2(\C,(1+|z|^2)\,dA)$.
Schwartz density in $H^1$, followed by smooth cutoffs, and density in
the weighted $L^2$ space
\cite[Section~7.2 and Theorem~0.40]{Tes14} show that $\DD_\C$ is
a core for both operators. It is invariant under both, so
\eqref{eq:planeclosure} follows. Since
$\esssup_{z\in\C}|z|=\infty$, the operator $M_z$ and its core
restriction $Z_\C$ are unbounded.

Zero extension defines an isometry
$J_\Omega\colon L^2(\Omega)\to L^2(\C)$, maps $\DD_\Omega$
into $\DD_\C$, and satisfies
\begin{equation}\label{eq:extensions}
 NJ_\Omega f=J_\Omega P_\Omega f,\qquad
 M_zJ_\Omega f=J_\Omega Z_\Omega f
 \quad(f\in\DD_\Omega).
\end{equation}
These identities give the two normal extensions under this
identification. Finally, maximal multiplication by $z$ on
$L^2(\Omega)$, with domain
$\{f\in L^2(\Omega):zf\in L^2(\Omega)\}$, is normal and extends
$Z_\Omega$.
\end{proof}

\subsection{Linear combinations}\label{subsec:linearcombinations}

We now show that subnormality holds for every complex linear
combination. The distinction from the bounded examples of
Catepill\'an and Szyma\'nski is discussed in
Section~\ref{subsec:bounded-pencils}.

\begin{proposition}\label{prop:pencils}
For every nonempty open $\Omega\subseteq\C$ and all $a,b\in\C$,
the operator $aP_\Omega+bZ_\Omega$, with domain $\DD_\Omega$, is
subnormal. On the plane, its closure is normal and has
$\DD_\C$ as an invariant core.
\end{proposition}

\begin{proof}
Put $L_{a,b,\Omega}=aP_\Omega+bZ_\Omega$ on $\DD_\Omega$.

If $a=b=0$, the closure is the zero operator on $L^2(\Omega)$.
If $a=0$ and $b\ne0$, subnormality and the asserted plane closure
follow from the corresponding facts for $Z_\Omega$ and
$\overline{Z_\C}=M_z$.

Suppose that $a\ne0$, and put $c=b/a$. Multiplication by
\[
 u_c(z)=\exp\!\left(\frac{cz^2-\bar c\,\bar z^{\,2}}{2}\right)
\]
defines a unitary operator $U_{c,\Omega}$ on $L^2(\Omega)$.
Both $u_c$ and its inverse are smooth, so
$U_{c,\Omega}\DD_\Omega=\DD_\Omega$.
Since $\dz u_c=czu_c$, the product rule gives
\begin{equation}\label{eq:linearcombinationunitary}
 L_{a,b,\Omega}
 =U_{c,\Omega}^{-1}(aP_\Omega)U_{c,\Omega},
 \qquad \Dom(L_{a,b,\Omega})=\DD_\Omega.
\end{equation}
Subnormality follows from Lemma~\ref{lem:normalmodels}, since scalar
multiplication and unitary equivalence preserve subnormality.

On the plane, unitary conjugation preserves graph closures, so
\eqref{eq:planeclosure} yields
\begin{equation}\label{eq:linearcombinationclosure}
 \overline{L_{a,b,\C}}
 =U_{c,\C}^{-1}(aN)U_{c,\C},
 \qquad
 \Dom\bigl(\overline{L_{a,b,\C}}\bigr)
 =U_{c,\C}^{-1}H^1(\R^2).
\end{equation}
This closure is normal, and $\DD_\C$ is its invariant core.
\end{proof}

\subsection{A boundedly invertible component}

An affine change of the multiplier gives the following immediate
variant with a boundedly invertible component.

\begin{corollary}\label{cor:invertible}
On $\DD=C_c^\infty(\Disk)\subset L^2(\Disk)$, define
\[
 \widetilde P f=3\dz f,\qquad
 \widetilde Z f=\frac{2+z}{3}f.
\]
Then $(\widetilde P,\widetilde Z)$ and
$(\widetilde Z,\widetilde P)$ are $H$-positive definite, and
\[
 \widetilde P\widetilde Z-\widetilde Z\widetilde P=I_\DD.
\]
The operator $\widetilde P$ is unbounded and subnormal, whereas
$\widetilde Z$ extends to a boundedly invertible normal contraction
$\widetilde B$ on $L^2(\Disk)$, with
$\norm{\widetilde B}=1$ and $\norm{\widetilde B^{-1}}=3$.
Every complex linear combination of $\widetilde P$ and $\widetilde Z$,
with domain $\DD$, is subnormal.
\end{corollary}

\begin{proof}
Write $P=P_\Disk$ and $Z=Z_\Disk$. Formal normality and
$[\widetilde P^\#,\widetilde Z]=0$ allow us to apply
Lemma~\ref{lem:factor} in both orders; the product rule gives the
commutator. The operator $\widetilde P=3P$ is unbounded and
subnormal. For $a,b\in\C$,
\[
 a\widetilde P+b\widetilde Z
 =3aP+\tfrac b3 Z+\tfrac{2b}{3}I_\DD.
\]
Proposition~\ref{prop:pencils} gives a normal extension
of the first two terms; adding the scalar multiple of the identity
preserves normality. Finally, the symbol $(2+z)/3$ has essential
infimum of its modulus $1/3$ and essential supremum $1$ on $\Disk$.
This proves the asserted norms and invertibility, and multiplication
by its reciprocal $3/(2+z)$ preserves $\DD$.
\end{proof}

In particular, the unitary hypothesis on the first component in
\cite[Proposition~4.1]{Sto98} cannot be replaced by the assumption
that it extends to a boundedly invertible normal operator on the
ambient Hilbert space, even when the inverse preserves the common
domain: apply the corollary to the reversed pair.

\subsection{The unit disk}\label{subsec:disk}

Set $P=P_\Disk$, $Z=Z_\Disk$, and $\DD=C_c^\infty(\Disk)$.
Let $H_0^1(\Disk)$ be the closure of $\DD$ in $H^1(\Disk)$,
and let $A^2(\Disk)$ be the Bergman space of holomorphic functions
in $L^2(\Disk)$.

The following proposition records the standard minimal
Cauchy--Riemann realization \cite[Lemma~4.1]{BLRS21} and the
Bergman--Sobolev decomposition \cite[Lemma~3.1 (Havin)]{ARR96},
\cite[Section~2.2]{DL22}, together with their consequences for
this example, including nonnormality and the spectrum of the closure.

\begin{proposition}\label{prop:diskclosure}
Let $T=\overline P$ and let $B=M_z$ on $L^2(\Disk)$.
\begin{enumerate}
\item[\textup{(i)}]
The multiplier $B$ is bounded and normal, with
$\overline Z=B$ and $\norm Z=\norm B=1$. The differential
realizations are
\begin{equation}\label{eq:diskclosure}
 \Dom(T)=H_0^1(\Disk),\qquad Tf=\dz f,
\end{equation}
\begin{equation}\label{eq:adjointdomain}
 \Dom(T^*)=\{g\in L^2(\Disk):\dzb g\in L^2(\Disk)\},
 \qquad T^*g=-\dzb g,
\end{equation}
where derivatives are interpreted distributionally. Moreover,
\begin{equation}\label{eq:bergmanrange}
 \ker T^*=A^2(\Disk),\qquad
 \operatorname{Ran}T=A^2(\Disk)^\perp.
\end{equation}
\item[\textup{(ii)}]
The operator $T$ is unbounded and subnormal but not normal.
The multiplier $B$ preserves $\Dom(T)$ and
\begin{equation}\label{eq:closedcomm}
 (TB-BT)f=f,\qquad f\in\Dom(T).
\end{equation}
\item[\textup{(iii)}]
For every $\lambda\in\C$, the operator $T-\lambda I$ is injective
with closed range of infinite codimension, and
\begin{equation}\label{eq:boundedbelow}
 \norm{(T-\lambda I)f}\geq\tfrac14\norm f,
 \qquad f\in\Dom(T).
\end{equation}
Its adjoint satisfies
\begin{equation}\label{eq:shiftkernel}
 \ker(T^*-\bar\lambda I)=e^{-\bar\lambda\bar z}A^2(\Disk).
\end{equation}
Consequently, $\sigma(T)=\C$ and the point spectrum of $T$ is empty.
\end{enumerate}
\end{proposition}

\begin{proof}
For \textup{(i)}, the realizations \eqref{eq:diskclosure} and
\eqref{eq:adjointdomain}, together with closedness of the range,
are given by \cite[Lemma~4.1, pp.~3301--3302]{BLRS21}:
their operator $d_{1,0}$ on the disk is $-2iT$. To identify its
minimal domain with the closure of our test-function restriction,
use \eqref{eq:energy}: the graph norm of $P$ is equivalent to the
$H^1$ norm on $\DD$. The decomposition \eqref{eq:bergmanrange} is
the Bergman--Sobolev decomposition cited above. Finally, density of
$\DD$ gives $\overline Z=B$ and
$\norm Z=\norm B=\esssup_{z\in\Disk}|z|=1$.

For \textup{(ii)}, Proposition~\ref{prop:basic} implies that $T$
is unbounded. The normal extension $N$ in Lemma~\ref{lem:normalmodels},
being closed, extends $T$ under zero extension, so $T$ is subnormal.
We also record a bound needed for \textup{(iii)}. Extend $f\in\DD$
by zero to $(-1,1)^2$. The fundamental theorem of calculus and
Cauchy--Schwarz give
$\norm f\leq2\norm{\partial_x f}\leq4\norm{Pf}$.
Approximation yields $\norm{Tf}\geq\frac14\norm f$ on $\Dom(T)$.
Thus $\ker T=\{0\}$, whereas $\ker T^*=A^2(\Disk)\ne\{0\}$,
so $T$ is not normal. Multiplication by $z$ is continuous on
$H^1(\Disk)$ and preserves $\DD$; hence it preserves $H_0^1(\Disk)$.
The weak product rule now gives \eqref{eq:closedcomm}.

To prove \textup{(iii)}, fix $\lambda\in\C$. The multiplier
$V_\lambda=M_{\exp(\lambda z-\bar\lambda\bar z)}$ is unitary,
and $V_\lambda^{\pm1}$ preserve $H_0^1(\Disk)$, since they are
continuous on $H^1(\Disk)$ and preserve $\DD$.
The weak product rule gives
\begin{equation}\label{eq:similarity}
 T-\lambda I=V_\lambda T V_\lambda^{-1},
 \qquad\Dom(T-\lambda I)=H_0^1(\Disk).
\end{equation}
Hence every shift is injective with closed range and satisfies
\eqref{eq:boundedbelow}. Taking adjoints gives
$\ker(T^*-\bar\lambda I)=V_\lambda A^2(\Disk)$.
Since multiplication by $e^{\lambda z}$ maps $A^2(\Disk)$ onto
itself, this is \eqref{eq:shiftkernel}. These kernels are infinite
dimensional, as $A^2(\Disk)$ contains all holomorphic polynomials.
The range codimensions and the spectral assertions follow.
\end{proof}

The commutator \eqref{eq:closedcomm} is defined on all of $\Dom(T)$;
the Halmos inequalities remain assertions on the common invariant
domain $\DD$.

We now combine the algebraic conclusions of Proposition~\ref{prop:basic}
with Lemma~\ref{lem:normalmodels} and the normal-extension and closure
results in Propositions~\ref{prop:pencils} and~\ref{prop:diskclosure}
to prove Theorem~\ref{thm:main}.

\begin{proof}[Proof of Theorem~\ref{thm:main}]
Proposition~\ref{prop:basic} gives formal normality, nonsymmetry,
unboundedness of $P_\Omega$, both positivity assertions, the
factorization, and the commutator identity. It also excludes joint
subnormality. Proposition~\ref{prop:pencils} proves subnormality
of every complex linear combination.

On the plane, Proposition~\ref{prop:pencils} gives the normal
closures and common invariant core. Lemma~\ref{lem:normalmodels}
gives unboundedness of $Z_\C$, completing \textup{(i)}.

On the disk, Proposition~\ref{prop:diskclosure}\textup{(i)--(ii)}
gives the bounded normal multiplier, the domain of
$\overline{P_\Disk}$, and its failure of normality. This proves
\textup{(ii)}.
\end{proof}

\subsection{Holomorphic multipliers}

Lemma~\ref{lem:factor} identifies the admissible smooth multiplication
symbols as holomorphic. For holomorphic $h$,
the factorization \eqref{eq:holomorphicfactor} below is
\eqref{eq:factor} with $(S,T)=(P_\Omega,H_h)$; choosing $h(z)=z$
recovers \eqref{eq:mainidentity}.

\begin{corollary}\label{prop:holomorphic}
Let $\Omega\subseteq\C$ be nonempty and open, let
$h\in C^\infty(\Omega)$, and define
$H_hf=hf$ for $f\in\DD_\Omega=C_c^\infty(\Omega)$.
The following conditions are equivalent:
\begin{enumerate}
\item[\textup{(i)}] $(P_\Omega,H_h)$ is $H$-positive definite;
\item[\textup{(ii)}] $(H_h,P_\Omega)$ is $H$-positive definite;
\item[\textup{(iii)}] $h$ is holomorphic on $\Omega$.
\end{enumerate}
When these conditions hold, both components are individually subnormal
and
\begin{equation}\label{eq:holomorphiccomm}
 [P_\Omega,H_h]f=h'f,\qquad f\in\DD_\Omega.
\end{equation}
For all finitely supported families $(f_{m,n})_{m,n\geq0}$ in
$\DD_\Omega$, the positivity is given by
\begin{equation}\label{eq:holomorphicfactor}
 \mathcal P_{(P_\Omega,H_h)}(f)
 =\left\|\sum_{m,n\geq0}(-1)^m\overline h^{\,n}
                         \dzb^{\,m}f_{m,n}\right\|^2.
\end{equation}
If $h$ is nonconstant on at least one connected component of $\Omega$,
neither ordered pair is jointly subnormal. If $h\in L^\infty(\Omega)$,
the maximal multiplication operator by $h$ is bounded and normal; it is boundedly invertible
if and only if $\operatorname{ess\,inf}_\Omega|h|>0$.
\end{corollary}

\begin{proof}
The operator $H_h\in\LL^\#(\DD_\Omega)$ is formally normal,
with $H_h^\#=H_{\bar h}$, and
\[
 [P_\Omega^\#,H_h]f=-(\dzb h)f,
 \qquad f\in\DD_\Omega.
\]
This vanishes for every test function exactly when $h$ is holomorphic.
Lemma~\ref{lem:factor} gives the equivalences and
\eqref{eq:holomorphicfactor}; the product rule gives
\eqref{eq:holomorphiccomm}.

The normal extension of $P_\Omega$ is given in
\eqref{eq:extensions}. The maximal multiplier by $h$, on
$\{g\in L^2(\Omega):hg\in L^2(\Omega)\}$, is a normal extension
of $H_h$. If $h$ is nonconstant on a connected component, then
$h'\not\equiv0$ there, so $h'f\ne0$ for a suitable test function.
The joint-spectral-theorem argument in the proof of
Proposition~\ref{prop:basic}
therefore excludes joint subnormality.
The final assertions follow from the norm formula for multiplication
operators applied to $h$ and, when it exists, $1/h$.
\end{proof}

\section{Relation to earlier work}\label{sec:comparison}

We distinguish the classical ingredients of the construction from
its use as a counterexample, and identify the hypotheses of known
commutativity criteria that fail here.

\subsection{Relation to von Neumann's canonical example}
\label{subsec:von-neumann}

Von Neumann \cite[p.~61, footnote~37]{vN42} used canonical
quantities to show that $AB=BA\Rightarrow AB^*=B^*A$ is not a purely
formal consequence of normality. His calculation is formal and
leaves the operator domains unspecified.
On $\DD_\C=C_c^\infty(\R^2)$, put
\[
 P_1=i\partial_x,\quad P_2=i\partial_y,
 \qquad Q_1=M_x,\quad Q_2=M_y.
\]
These four restrictions are symmetric with their standard selfadjoint
closures, whereas the complex combinations
\[
 A_0=P_1+iP_2=2i\dzb,\qquad
 B_0=Q_1+iQ_2=M_z
\]
are formally normal and nonsymmetric. Since $A_0^\#=2i\dz$ and
$B_0^\#=M_{\bar z}$, the product rule gives
\begin{equation}\label{eq:vncommutators}
 [A_0,B_0]=0,\qquad
 [A_0,B_0^\#]=[A_0^\#,B_0]=2iI_{\DD_\C},
\end{equation}
where $[U,V]=UV-VU$. The first two relations occur in the footnote;
the third follows by taking formal adjoints. Our pair is exactly
\[
 (P_\C,Z_\C)=\bigl(A_0^\#/(2i),B_0\bigr),
 \qquad P_\C^\#=-A_0/(2i).
\]
Hence $[P_\C,Z_\C]=I_{\DD_\C}$ and
$[P_\C^\#,Z_\C]=0$; the latter gives $H$-positivity by
Lemma~\ref{lem:factor}. Thus the original pair commutes on the
test-function domain, whereas our pair does not. These identities
do not assert strong commutativity of closed realizations.

By Proposition~\ref{prop:basic}, neither component on any nonempty
open $\Omega$ is symmetric, so neither has a selfadjoint extension,
even in a larger space, since restrictions of selfadjoint operators
are symmetric. Their normal extensions are given by Lemma~\ref{lem:normalmodels}.
Fuglede \cite[p.~35]{Fug50} recalls the classical example; see also
\cite[Section~6.1, pp.~1146--1147]{Berg25}.

\subsection{Bounded examples with subnormal linear combinations}
\label{subsec:bounded-pencils}

Catepill\'an and Szyma\'nski work with bounded operators.
Their Example~3.2 and Corollary~3.3 \cite[p.~193]{CS04} give
noncommuting bounded isometries with orthogonal ranges such that every
complex linear combination is a scalar multiple of an isometry, hence
subnormal; see also
\cite[Example~31]{CiS07}. Such a pair cannot be $H$-positive definite
in either order, by \cite[Theorem~3.2]{Sto98}.
In our example the differential component is unbounded, both
components are formally normal on the common invariant domain,
and both orders are $H$-positive definite. On the plane every
linear combination has a normal closure.

The bounded isometries above are not formally normal, so
Corollary~\ref{cor:pencil-positivity} does not apply to them.

\subsection{Sufficient conditions for joint subnormality}

The positivity conditions in several related extension theorems
include ordinary commutativity as a separate assumption.
For example, the family theorem \cite[Theorem~2]{JBS90} assumes
condition~(2) of that paper; its subnormality conclusion also requires
the analytic-vector condition~(5). The single-operator antecedent
\cite[Theorem~1]{JBS88} gives Halmos--Bram positivity under generalized
commutation relations, and \cite[Theorem~2]{JBS88} adds a
quasianalytic-vector hypothesis to obtain subnormality.
Likewise, the Halmos--Bram--Ito condition in \cite[p.~423]{SS03}
includes commutativity. In contrast, \eqref{eq:Hpositive} is only
the ordered positivity inequality.

A vector $f\in\DD$ is quasianalytic for $A_1$ if
\[
 \sum_{n=1}^\infty\norm{A_1^n f}^{-1/n}=\infty,
\]
with $0^{-1/n}=\infty$. Denote the set of these vectors by $\Qcal(A_1)$.
The role of quasianalytic vectors in normal-extension results is developed
in \cite{SS85}.

Theorem~3.3 of \cite{Sto98} gives joint subnormality of an
$H$-positive definite pair $(A_1,A_2)$ if the common domain is spanned by
quasianalytic vectors of $A_1$ and
\begin{equation}\label{eq:growthcondition}
 \sup_{f\in\DD}\sup_{k\geq0}
 \lim_{n\to\infty}\norm{A_1^kA_2^n f}^{1/n}<\infty.
\end{equation}

The following corollary locates the disk example relative to this
criterion: the full growth condition holds, while the quasianalytic
spanning hypothesis fails. The growth conclusion also follows from
\cite[Lemma~3.1\textup{(ii)}]{Sto98}; we give a direct multiplier
argument and then apply Theorem~3.3 of that paper.

\begin{corollary}\label{prop:growth}
For $P=P_\Disk$, $Z=Z_\Disk$, and $\DD=C_c^\infty(\Disk)$,
\begin{equation}\label{eq:exactgrowth}
 \sup_{f\in\DD}\sup_{k\geq0}
 \lim_{n\to\infty}\norm{P^kZ^n f}^{1/n}=1,
 \qquad
 \DD\ne\spanop\Qcal(P).
\end{equation}
All limits in \eqref{eq:exactgrowth} exist. For each fixed
$f\in\DD$, their supremum over $k$ is strictly less than $1$.
\end{corollary}

\begin{proof}
Formal normality and $ZP^\#=P^\#Z$ give
\[
 \norm{P^kZ^nf}=\norm{z^n\dzb^{\,k}f},
 \qquad f\in\DD,\quad k,n\geq0.
\]
For $g=\dzb^{\,k}f\ne0$, the finite-measure $L^p$ limit
\cite[Problem~0.33]{Tes14}, applied to $d\mu_g=|g|^2dA$, gives
\[
 \lim_{n\to\infty}\norm{z^ng}^{1/n}
 =\lim_{n\to\infty}\norm{|z|}_{L^{2n}(\mu_g)}
 =\norm{|z|}_{L^\infty(\mu_g)}.
\]
For $g=0$ the limit is zero. For fixed nonzero $f$, all these limits
are at most $\max_{\supp f}|z|<1$. Conversely, take $k=0$ and
nonzero test functions supported in $\{r<|z|<1\}$, for arbitrary
$0<r<1$. The supremum is therefore $1$, and no fixed test function
attains it.

If $\DD=\spanop\Qcal(P)$, then \cite[Theorem~3.3]{Sto98}
would make $(P,Z)$ jointly subnormal, hence commutative, contrary
to \eqref{eq:maincomm}.
\end{proof}

\begin{remark}\label{rem:fuglede}
The Fuglede argument in \cite[Theorem~3.2]{Sto98} does not apply:
on the plane both normal closures are unbounded, whereas on the disk
the differential closure is not normal. Using the differential
operator as an intertwiner would also violate the boundedness
hypothesis of \cite{Fug50}.

An unbounded version states that, for closed densely defined $A$
with $\sigma(A)\ne\C$ and bounded normal $C$,
$CA\subseteq AC$ implies $C^*A\subseteq AC^*$
\cite[Remark~2.2]{JJS14}; see also \cite[Theorem~3.4]{DMB22}.
For $T=\overline{P_\Disk}$ and $C=M_{\bar z}$, both $C$ and
$C^*$ preserve $\Dom(T)=H_0^1(\Disk)$, by smooth approximation.
The weak product rule gives
\[
 CT\subseteq TC,\qquad
 (TC^*-C^*T)f=f\quad(f\in\Dom(T)).
\]
Thus $C^*T\not\subseteq TC^*$, while $\sigma(T)=\C$ by
Proposition~\ref{prop:diskclosure}.

Failure without the resolvent hypothesis is classical: Fuglede's
1954 example has a unitary $U$ and a closed symmetric $A$ with
$UA\subseteq AU$ but $U^*A\not\subseteq AU^*$
\cite[Remark~3.5]{DMB22}. There $U^*$ cannot preserve $\Dom(A)$,
since applying $AUg=UAg$ to $g=U^*f$ would give adjoint
commutation. In the disk example both multipliers preserve
$\Dom(T)$, and the failure is the nonzero commutator above.
\end{remark}

\begin{remark}
None of the noncommuting pairs above is Sz.-Nagy positive.
Indeed, for tuples on a common invariant domain, Sz.-Nagy positivity
is equivalent to $H$-positive definiteness together with commutativity
\cite[Proposition~5.1]{Sto98}.
\end{remark}

\section*{Acknowledgements}

The first author thanks OpenAI for providing access to ChatGPT through
the ChatGPT for Academic Researchers program.

\section*{Declaration of generative AI and
AI-assisted technologies in the manuscript preparation process}

The authors defined the research focus, formulated the mathematical
problems, and directed the research. During manuscript preparation, they
used ChatGPT (OpenAI, [GPT-6 Astra]) iteratively to discuss candidate
proof strategies, assist with literature searches, and improve the
language and presentation. The final manuscript was written, revised,
and verified by the authors, who take full responsibility for its content.


\begin{thebibliography}{99}

\bibitem{ARR96}
A.~Aleman, S.~Richter, and W.~T.~Ross,
\emph{Bergman spaces on disconnected domains},
Canad. J. Math. \textbf{48} (1996), no.~2, 225--243,
\href{https://doi.org/10.4153/CJM-1996-011-5}
{doi:10.4153/CJM-1996-011-5}.

\bibitem{Ath88}
A.~Athavale, \emph{On joint hyponormality of operators},
Proc. Amer. Math. Soc. \textbf{103} (1988), no.~2, 417--423,
\href{https://doi.org/10.2307/2047154}{doi:10.2307/2047154}.

\bibitem{BLRS21}
J.-M.~Barbaroux, L.~Le Treust, N.~Raymond, and E.~Stockmeyer,
\emph{On the semiclassical spectrum of the Dirichlet--Pauli operator},
J. Eur. Math. Soc. \textbf{23} (2021), no.~10, 3279--3321,
\href{https://doi.org/10.4171/JEMS/1085}{doi:10.4171/JEMS/1085}.

\bibitem{Berg25}
C.~Berg, K.~B\"or\"oczky, M.~El Kadiri, M.~Kolountzakis,
N.~Zorii, and L.~Zsid\'o,
\emph{Selected gems from the mathematics of Bent Fuglede---a centenary
tribute}, Anal. Math. \textbf{51} (2025), no.~4, 1117--1154,
\href{https://doi.org/10.1007/s10476-025-00124-2}
{doi:10.1007/s10476-025-00124-2}.

\bibitem{Bram55}
J.~Bram, \emph{Subnormal operators}, Duke Math. J. \textbf{22} (1955),
75--94.

\bibitem{CS04}
X.~Catepill\'an and W.~Szyma\'nski, \emph{Linear combinations of
isometries}, Rocky Mountain J. Math. \textbf{34} (2004), no.~1,
187--193,
\href{https://doi.org/10.1216/rmjm/1181069898}
{doi:10.1216/rmjm/1181069898}.

\bibitem{CiS07}
D.~Cicho\'n and J.~Stochel, \emph{Subnormality, analyticity and
perturbations}, Rocky Mountain J. Math. \textbf{37} (2007), no.~6,
1831--1869,
\href{https://doi.org/10.1216/rmjm/1199649826}
{doi:10.1216/rmjm/1199649826}.

\bibitem{DMB22}
S.~Dehimi, M.~H.~Mortad, and A.~Bachir,
\emph{Unbounded generalizations of the Fuglede--Putnam theorem},
Rend. Istit. Mat. Univ. Trieste \textbf{54} (2022), Art.~7, 9~pp.,
\href{https://doi.org/10.13137/2464-8728/33883}
{doi:10.13137/2464-8728/33883}.

\bibitem{DL22}
B.~B.~Delgado and J.~Leblond,
\emph{Bounded extremal problems in Bergman and Bergman--Vekua spaces},
Complex Var. Elliptic Equ. \textbf{67} (2022), no.~1, 224--238,
\href{https://doi.org/10.1080/17476933.2020.1818732}
{doi:10.1080/\allowbreak17476933.2020.1818732}.

\bibitem{Fug50}
B.~Fuglede, \emph{A commutativity theorem for normal operators},
Proc. Nat. Acad. Sci. U.S.A. \textbf{36} (1950), 35--40.

\bibitem{Hal50}
P.~R.~Halmos, \emph{Normal dilations and extensions of operators},
Summa Brasil. Math. \textbf{2} (1950), 125--134.

\bibitem{Ito58}
T.~Ito, \emph{On the commutative family of subnormal operators},
J. Fac. Sci. Hokkaido Univ. Ser. I \textbf{14} (1958), 1--15.

\bibitem{JJS14}
Z.~J.~Jab\l{}o\'nski, I.~B.~Jung, and J.~Stochel,
\emph{Unbounded quasinormal operators revisited},
Integral Equations Operator Theory \textbf{79} (2014), no.~1, 135--149,
\href{https://doi.org/10.1007/s00020-014-2133-1}
{doi:10.1007/s00020-014-2133-1}.

\bibitem{Jor87}
P.~E.~T.~Jorgensen, \emph{Commutative algebras of unbounded operators},
J. Math. Anal. Appl. \textbf{123} (1987), no.~2, 508--527,
\href{https://doi.org/10.1016/0022-247X(87)90327-1}
{doi:10.1016/0022-247X(87)90327-1}.

\bibitem{vN42}
J.~von Neumann, \emph{Approximative properties of matrices of high
finite order}, Portugal. Math. \textbf{3} (1942), 1--62.

\bibitem{Sto98}
J.~Stochel, \emph{Positive definiteness and commutativity of operators},
Proc. Amer. Math. Soc. \textbf{126} (1998), no.~2, 431--440,
\href{https://doi.org/10.1090/S0002-9939-98-04075-1}
{doi:10.1090/S0002-9939-98-04075-1}.

\bibitem{JBS88}
J.~B.~Stochel, \emph{Subnormality and generalized commutation relations},
Glasgow Math. J. \textbf{30} (1988), no.~3, 259--262,
\href{https://doi.org/10.1017/S0017089500007333}
{doi:10.1017/S0017089500007333}.

\bibitem{JBS90}
J.~B.~Stochel, \emph{Subnormality and generalized commutation relations
of families of operators}, Glasgow Math. J. \textbf{32} (1990),
no.~2, 231--238,
\href{https://doi.org/10.1017/S0017089500009277}
{doi:10.1017/S0017089500009277}.

\bibitem{SS85}
J.~Stochel and F.~H.~Szafraniec,
\emph{On normal extensions of unbounded operators.~I},
J. Operator Theory \textbf{14} (1985), 31--55.

\bibitem{SS03}
J.~Stochel and F.~H.~Szafraniec, \emph{Domination of unbounded operators
and commutativity}, J. Math. Soc. Japan \textbf{55} (2003), no.~2,
405--437,
\href{https://doi.org/10.2969/jmsj/1191419124}
{doi:10.2969/jmsj/1191419124}.

\bibitem{Tes14}
G.~Teschl, \emph{Mathematical Methods in Quantum Mechanics:
With Applications to Schr\"odinger Operators}, 2nd ed.,
Graduate Studies in Mathematics~157, American Mathematical Society,
Providence, RI, 2014,
\href{https://www.mat.univie.ac.at/~gerald/ftp/book-schroe/schroe2.pdf}
{author-hosted edition}.

\end{thebibliography}
\end{document}